\documentclass[12pt]{article}
\usepackage{amsmath,amssymb,amsthm,amsfonts,mathrsfs}
\usepackage{appendix}
\usepackage{array,bm,enumitem,graphics,xcolor,yfonts,colonequals}
\usepackage{stmaryrd}
\usepackage[alphabetic]{amsrefs}
\usepackage[all,cmtip]{xy}
\usepackage{tikz-cd}
\usepackage[colorlinks,anchorcolor=blue,citecolor=blue,linkcolor=blue,urlcolor=blue,bookmarksopen=true]{hyperref}
\usepackage{comment}
\usepackage{mathtools}
\usepackage[margin=1in]{geometry}

\usepackage{titlesec}
\titleformat{\section}
  {\normalfont\large\bf}{\thesection}{1em}{}
\titleformat{\subsection}[runin]
  {\normalfont\normalsize\bf}{\thesubsection}{1em}{}
\titleformat{\part}[hang]{\normalfont\Large\bfseries}{\thepart\quad}{0pt}{}
\titlespacing{\part}{0pt}{3.5ex plus 1ex minus .2ex}{2.3ex plus .2ex}

\usepackage{fancyhdr}
\fancypagestyle{titlepage}
{
	\fancyhf{}

	\fancyfoot[l]{
	\href{https://mathscinet.ams.org/mathscinet/msc/msc2020.html}
		{\emph{2020 Mathematics Subject Classification}}
		14F08, 
        53C35 
        \\
		\emph{Keywords}:
        Bridgeland stability conditions,
        convexity,
        K3 categories,
        mass functions,
        metric gradient flow,
        period domains
	}
}

\AtBeginDocument{%
	\def\MR#1{}
}

\newcommand{\bC}{\mathbb{C}}    
\newcommand{\bD}{\mathbb{D}}
\newcommand{\bP}{\mathbb{P}}    
\newcommand{\bQ}{\mathbb{Q}}    
\newcommand{\bR}{\mathbb{R}}    
\newcommand{\bZ}{\mathbb{Z}}    

\newcommand{\cP}{\mathcal{P}}   

\newcommand{\sD}{\mathscr{D}}   

\newcommand{\sP}{\mathscr{P}}   

\newcommand{\Db}{\mathrm{D^b}}  

\newcommand{\red}{\mathrm{red}}
\newcommand{\SO}{\mathrm{SO}}           

\newcommand{\Stab}{\mathrm{Stab}} 

\newcommand{\Kn}{\mathrm{K}_{\mathrm{num}}}
\newcommand{\C}{\mathbb C}
\newcommand{\R}{\mathbb R}
\newcommand{\Z}{\mathbb Z}
\newcommand{\Forg}{\mathrm{Forg}}

\newcommand{\Aut}{\operatorname{Aut}}   
\newcommand{\Hom}{\operatorname{Hom}}   

\newcommand*\dif{\mathop{}\!\mathrm{d}}

\newtheorem*{thm*}{Theorem}
\newtheorem*{prop*}{Proposition}
\newtheorem*{cor*}{Corollary}
\newtheorem{thm}{Theorem}[section]
\newtheorem{prop}[thm]{Proposition}
\newtheorem{cor}[thm]{Corollary}
\newtheorem{lem}[thm]{Lemma}

\newtheorem{assumption}[thm]{Assumption}

\numberwithin{equation}{section}

\theoremstyle{definition}
\newtheorem{defn}[thm]{Definition}

\newtheorem{rmk}[thm]{Remark}

\begin{document}
\title{Contractibility of stability spaces of K3 categories I: \\
A convexity criterion}
\author{Yu-Wei Fan, Tsung-Ju Lee, Chunyi Li}
\date{}

\newcommand{\ContactInfo}{{
\bigskip\footnotesize

\bigskip
\noindent Y.-W.~Fan,
\textsc{Center for Mathematics and Interdisciplinary Sciences, Fudan University \\
Shanghai 200433, China}
\par\nopagebreak
\smallskip
\noindent\textsc{Shanghai Institute for Mathematics and Interdisciplinary Sciences (SIMIS) \\ 
Shanghai 200433, China}
\par\nopagebreak
\noindent\textsc{Email:} \texttt{yuweifanx@gmail.com}

\bigskip
\noindent T.-J.~Lee,
\textsc{Department of Mathematics, National Cheng Kung University \\
Tainan 70101, Taiwan}
\par\nopagebreak
\noindent\textsc{Email:} \texttt{tsungju@gs.ncku.edu.tw}

\bigskip
\noindent C.~Li,
\textsc{Mathematics Institute, University of Warwick \\
Coventry CV4 7AL, United Kingdom}
\par\nopagebreak
\noindent\textsc{Email:} \texttt{c.li.25@warwick.ac.uk}

}}

\maketitle
\thispagestyle{titlepage}

\begin{abstract}
This is the first in a series of papers establishing the contractibility of distinguished components of stability manifolds of K3 categories.

Assuming the usual covering property for the central charge map as that in the K3 surfaces case, we consider normalized mass functions on the universal cover $\widetilde{\bD^\circ}$ of the root hyperplane complement in the period domain, and their lower semicontinuous extensions to the metric completion $\overline{\widetilde{\bD^\circ}}$.

The main result of this paper is that the distinguished component is contractible if the extended mass function of every spherical object is geodesically convex on $\overline{\widetilde{\bD^\circ}}$.
\end{abstract}

\setcounter{tocdepth}{2}
\tableofcontents

\section{Introduction}

Since Bridgeland's foundational work on stability conditions \cites{Bri07,Bri08}, understanding the global topology of spaces of stability conditions, known as stability manifolds, has been a fundamental problem. For a long time, it was widely expected that the stability manifold might always be contractible. Indeed, over the years, the contractibility of the stability manifold, or of a distinguished connected component thereof, has been established in a wide range of examples.

However, recent developments have shown that this expectation is overly optimistic. Even for smooth projective varieties, stability manifolds can have infinitely many connected components \cite{Nor26}. For general triangulated categories, examples of stability manifolds with nontrivial higher homotopy groups have also been found \cite{ChenHuangQiuYu}. 

However$^2$, let us return to the very beginning of the story of stability manifolds and to one of its first crucial examples, namely K3 surfaces. It remains unknown whether the stability manifold of a K3 surface (of higher Picard rank) is connected, simply-connected and even contractible. Even given the examples as that in \cites{Nor26,ChenHuangQiuYu}, there are  still some reasons to be optimal in the K3 surface case. Fortunately or unfortunately, the latest GPT model, Astra-6.3, appears to have confirmed this expectation. In this series of papers, we shall  present this in a form that is easier for human to read and understand. The purpose of this first paper is to put a flag on this problem and explain the main idea.

Let us now focus on stability manifolds of K3 categories. The significance of the contractibility problem is particularly apparent in the study of autoequivalences of \(\Db(X)\) for K3 surfaces $X$. For a smooth projective K3 surface, the cohomological representation gives rise to a short exact sequence 
$$
1\to \Aut^0(\Db(X)) \to \Aut(\Db(X)) \to \Aut^+(\widetilde{H}(X,\bZ)) \to 1,
$$
where $\Aut^+(\widetilde{H}(X,\bZ))$ is the group of orientation-preserving Hodge isometries of the Mukai lattice \cite{HMS09}*{Corollary~3}. While this group can be studied using lattice-theoretic methods, understanding the kernel $\Aut^0(\Db(X))$ is considerably more difficult.

Bridgeland \cite{Bri08} provided a geometric approach to understanding this kernel by exhibiting a distinguished connected component $\Stab^\dagger(X)$ as a covering space of a hyperplane complement $\cP_0^+(X)$. He further conjectured that this component is simply connected and preserved by all autoequivalences. An affirmative answer to this conjecture would yield an isomorphism
$$
\Aut^0(\Db(X))\cong\pi_1(\cP_0^+(X)),
$$
thereby reducing the study of $\Aut^0(\Db(X))$ to a problem in the topology of hyperplane complements.
Bayer and Bridgeland \cite{BB17} subsequently established this conjecture for K3 surfaces of Picard rank one, proving in fact that $\Stab^\dagger(X)$ is contractible.

More generally, analogous covering properties have been established for several classes of K3 categories, including derived categories of twisted K3 surfaces and Kuznetsov components of cubic fourfolds and Gushel--Mukai fourfolds and sixfolds \cites{HMS08,BayerMacriMMP,BLMNPS,PPZ22,BLMS23}.

In this paper, we establish a general criterion for the contractibility of these distinguished components in terms of the geodesic convexity of mass functions associated with spherical objects.
We work under the following assumptions.

\begin{assumption}
\label{assumption:K3-cat}
We assume $\sD$ is a $\bC$-linear, Hom-finite, $2$-Calabi--Yau triangulated category, satisfying the following:
\begin{enumerate}[label=(\roman*)]
    \item The numerical Grothendieck group equipped with the Mukai pairing
    $$
    \Kn(\sD)=\mathrm{K}_0(\sD)/\operatorname{rad}\chi, \qquad
    (v(E),v(F))=-\chi(E,F)
    $$
    is an even nondegenerate lattice of signature $(2,\rho)$.
    \item There is a connected component $\Stab^\dagger(\sD)$ of the stability manifold, such that the forgetful map of the central charge
    $$
    \Forg \colon \Stab^\dagger(\sD) \to \cP_0^+(\Kn(\sD))
    $$
    is a covering map onto its image, see the remark below and Section \ref{sec:periodmap} for more precise description.
\end{enumerate}
\end{assumption}

\begin{rmk}
\label{rmk:assumption-k3}
\begin{enumerate}[label=(\roman*)]
    \item Assumption~\ref{assumption:K3-cat} holds for the derived categories of (twisted) K3 surfaces, as well as the Kuznetsov components of cubic fourfolds and Gushel--Mukai fourfolds and sixfolds.
    
    \item It is convenient to reformulate the covering property in Assumption~\ref{assumption:K3-cat} in terms of the associated period domain. We shall use the following description throughout the paper.
    
    Let $\bD$ be the period domain of oriented positive real two-planes in $\Kn(\sD)_\bR$, and let
    $$
    \bD^\circ= \bD\backslash\bigcup_{\delta\in\Delta}\delta^\perp, \qquad \Delta=\{\delta\in \Kn(\sD):(\delta,\delta)=-2\}.
    $$
    Identifying the central charge element with elements in $\Kn(\sD)_\R$ via the Mukai pairing \[Z_\sigma(-)=(\Omega_\sigma,-),\] we may consider the reduced stability manifold
    $$
    \Stab^\dagger_{\red}(\sD) \coloneqq
    \{\sigma\in\Stab^\dagger(\sD) : (\Omega_\sigma,\Omega_\sigma)=0\}.
    $$
    By the argument of \cite{BB17}*{Lemma~2.1}, there are homotopy equivalences
    $$
    \Stab^\dagger(\sD) \simeq \Stab^\dagger_{\red}(\sD) \simeq  \Stab^\dagger_{\red}(\sD)/\bC.
    $$
    The covering property in Assumption~\ref{assumption:K3-cat} is equivalent to requiring that the induced map \[\Stab^\dagger_\red(\sD)/\bC \to \bD^\circ\]  be a covering map.
\end{enumerate}
\end{rmk}

Therefore, under Assumption~\ref{assumption:K3-cat}, we have a sequence of covering maps
\[\widetilde{\bD^\circ} \to \Stab^\dagger_{\red}(\sD)/\bC \to \bD^\circ,\] where $\widetilde{\bD^\circ}$ denotes the universal cover of $\bD^\circ$.

To prove the contractibility of $\Stab^\dagger(\sD)$, it therefore suffices to show that the first covering map is an isomorphism, and that $\widetilde{\bD^\circ}$ is contractible.
Our approach relies on two key ingredients.
\begin{enumerate}[label=(\roman*)]
    \item We equip $\bD^\circ$ with the trace metric on $\bD$ (see Section \ref{sec:tracemetric}), pull it
    back to $\widetilde{\bD^\circ}$, and consider the metric completion $\overline{\widetilde{\bD^\circ}}$.
    
    \item For each object $E\in\sD$, we consider the normalized mass function $m_E$ on $\Stab^\dagger_{\red}(\sD)/\bC$ (see Section \ref{sec:massfunction}), its pullback to $\widetilde{\bD^\circ}$, and its lower semicontinuous extension $\overline{m}_E$ to $\overline{\widetilde{\bD^\circ}}$.
\end{enumerate}

Our main result is the following.

\begin{thm}
\label{thm:intro-convex-to-contractible}
Let $\sD$ be a category satisfying Assumption~\ref{assumption:K3-cat}. Suppose that, for every spherical object $E\in\sD$, the extended mass function
$$
\overline{m}_E\colon\overline{\widetilde{\bD^\circ}}\to\bR_{\geq0}
$$
is geodesically convex. Then $\Stab^\dagger(\sD)$ is contractible.
\end{thm}

\begin{rmk}
Our approach to contractibility naturally divides into two parts: 1.~establishing a general criterion in terms of the geodesic convexity of mass functions; 2.~proving the convexity of mass functions.

The second part requires a detailed analysis of the boundary behavior of stability conditions and substantial categorical arguments of a different nature from the metric and topological arguments developed in the present paper. We therefore defer this part of the proof to the upcoming sequel, where we establish the geodesic convexity of the extended mass functions for \emph{all} objects under Assumption~\ref{assumption:K3-cat}.

Together with Theorem~\ref{thm:intro-convex-to-contractible}, this yields the contractibility of the distinguished stability components of derived categories of all (twisted) projective K3 surfaces, and Kuznetsov components of smooth cubic fourfolds and smooth Gushel--Mukai fourfolds and sixfolds.
\end{rmk}

\begin{rmk}
The starting point of our approach is a geometric observation concerning the period domain $\bD$.
When equipped with the trace metric, the symmetric space $\bD$ has the property that, for every $v\in \Lambda_\bR$, the function
$$
\bD \to\bR_{\geq 0}, \qquad p\mapsto |Z_p(v)|
$$
is geodesically convex (Lemma~\ref{lem:Zconvex}).
Using this, we show that the normalized mass function of every object is geodesically convex on $\widetilde{\bD^\circ}$ (Proposition~\ref{prop:massconvY}).

The main difficulty, which will be addressed in the sequel, lies in showing that this convexity persists to the metric completion $\overline{\widetilde{\bD^\circ}}$, where geodesics may pass through boundary points.
\end{rmk}

\medskip
\noindent\textbf{Proof strategy.}
We begin by comparing our approach with that of Bayer--Bridgeland~\cite{BB17} for K3 surfaces of Picard rank one. Both approaches use flows to establish contractibility, but the boundary plays essentially \emph{opposite} roles in the two arguments:
\begin{itemize}
    \item Bayer--Bridgeland construct a flow that decreases the width of a skyscraper sheaf, and use it to retract the reduced stability manifold onto the geometric chamber. A crucial step in their argument is to show that the flow \emph{avoids} the ``holes'' in the period domain, in other words, the loci where the central charge of a root vanishes \cite{BB17}*{Section~5}.

    This elegant approach, which has been known to experts for several years, is very hard to generalize to higher Picard rank cases, especially when some $\delta^\perp$'s as that in Remark \ref{rmk:assumption-k3}  intersect with each other.
    \item In our approach, we work on the metric completion $\overline{\widetilde{\bD^\circ}}$, and construct a gradient flow that retracts $\overline{\widetilde{\bD^\circ}}$ onto a contractible boundary stratum.
    In the case of Picard rank one, this amounts to contracting $\overline{\widetilde{\bD^\circ}}$ to a single point lying over one of the holes, which Bayer--Bridgeland have to avoid.
\end{itemize}

We now explain the proof in more detail.

\noindent Choose a maximal codimension boundary stratum of $\bD\backslash\bD^\circ$. The stratum lifts to copies of isometric boundary strata in $\overline{\widetilde{\bD^\circ}}$. 

Fix one such stratum $B$.  For a simple basis of the incident root system associated to the stratum $B$, we may associate spherical objects $E_1,\ldots,E_k$ of the corresponding classes such that their extended masses $\overline{m}_{E_i}$ vanish on $B$ (Propsition~\ref{prop:boundaryroottospherical}).

Now, under the convexity assumption of the theorem, we shall show in Proposition~\ref{prop:sum-of-mass-at-max-incidence} that the sum of these extended mass functions \[F \coloneqq \sum_{i=1}^k \overline{m}_{E_i} \colon \overline{\widetilde{\bD^\circ}}\to\bR_{\geq0}\] satisfies \[F^{-1}(0)=B, \qquad  F(x)\geq c\cdot d(x,B) \quad \forall x\in \overline{\widetilde{\bD^\circ}}\] for some constant $c>0$.

The first property of $F$ implies that the deck transformation group of $\widetilde{\bD^\circ}\to \Stab^\dagger_\red(\sD)/\bC$ fixes every point in $B$ (Corollary~\ref{cor:H-fix-max-incidence}). We may then find two such strata with disjoint incident root systems (Lemma~\ref{lem:displacing-isometry}), and show that their stabilizers have trivial intersection (Lemma~\ref{lem:disjoint-incidence-stabilizer}). It then follows that $\Stab^\dagger_\red(\sD)/\bC$ is the universal cover of $\bD^0$.

The second property of $F$ ensures that the metric gradient flow of $F$ reaches the stratum $B$ in finite time, and gives a deformation retraction of $\overline{\widetilde{\bD^\circ}}$ onto $B$ (Proposition~\ref{prop:finite-time-arrival}).
Since $B$ is contractible and the inclusion
$\widetilde{\bD^\circ}\hookrightarrow\overline{\widetilde{\bD^\circ}}$
is a homotopy equivalence (Proposition~\ref{prop:completion-geodesic-homotopy}), this proves the theorem.

\medskip
\noindent\textbf{Organization of the paper.}
In Section~\ref{sec:period-domain}, we study the geometry of the period domain and its universal covers, with particular emphasis on the metric completion of the universal cover and its boundary strata.

In Section~\ref{sec:Stab-Mass}, we establish the geodesic convexity of normalized mass functions on $\widetilde{\bD^\circ}$, construct their lower semicontinuous extensions to $\overline{\widetilde{\bD^\circ}}$, and relate the root systems at the boundary to spherical objects with vanishing mass.

In Section~\ref{sec:Convexity-Contractible}, we prove Theorem~\ref{thm:intro-convex-to-contractible} by showing that the covering map $\widetilde{\bD^\circ}\to \Stab^\dagger_\red(\sD)/\bC$ is an isomorphism, and constructing a deformation retraction of $\overline{\widetilde{\bD^\circ}}$ onto a contractible boundary stratum.

Finally, in Appendix~\ref{sec:appendix}, we establish the existence of the metric gradient flow used in the proof of contractibility.

\medskip
\noindent\textbf{Acknowledgment.}
Y.F.~is partially supported by the National Natural Science Foundation of China (Grant No.~12401053). 
T.L.~is partially supported by Taiwan NSTC under Grant No.~115-2115-M-006-013-MY3.
C.L.~is supported by the Royal Society University Research Fellowship URF/R1/251025 ``Stability condition and application in algebraic geometry''. During the preparation of this work, we shared some of our ideas or partial progress on the project with Arend~Bayer, Zhiyu~Liu, Laura~Pertusi, and Xiaolei~Zhao. We sincerely appreciate that they keep the conversation confidential.

\medskip
\noindent\textbf{AI disclosure.}
The major idea, more precisely, the connection between the metric completion of $\widetilde{\bD^\circ}$ and the contractibility of the stability spaces, was suggested by GPT-5.6 in September 2026. During the preparation of this work, we were petrified by the extraordinary mathematical ability of Astra 6.3, which proved the geodesic convexity of $\overline{m}_E$ in all cases and even more. Due to the sinking cost, instead of taking a big sleep, we think one better thing we can do is to write up and post the part that we understand so far. The major part of the paper is written by us, as should be clear from the context. Due to our bad taste on music, we shall not share a song to claim the full responsibility.

\section{Period domains and their covers}
\label{sec:period-domain}

In this section, we discuss the trace metric (or Killing form, Weil--Peterson metric) on ${\SO^+(2,\rho)}/{\SO(2)\times\SO(\rho)}$ which can be viewed as a canonical local model of stability manifold due to the effective deformation theorem, see \cite{BayerShortproof}.

\subsection{The trace metric and geodesics}\label{sec:tracemetric}
Let $\Lambda$ be an even lattice of signature $(2,\rho)$ with $\rho>0$. Fix one connected component $\bD$ of the Grassmannian of oriented positive two-planes in $\Lambda_{\bR}$.  It follows that $\bD$ is the symmetric space or homogeneous space
\[\bD\cong\frac{\SO^+(2,\rho)}{\SO(2)\times\SO(\rho)}.\]

For each point (of plane) $p\in\bD$, we may choose an oriented orthonormal basis $e_1,e_2$ of $p$. Then the map $p\mapsto[e_1+\mathsf i\, e_2]$ also realizes $\bD$ as 
\[\bD \cong \{[\Omega]\in\bP(\Lambda_{\bC}):(\Omega,\Omega)=0,\ (\Omega,\overline{\Omega})>0\}^+,\]
where  $+$ denotes the chosen component.

We define the \emph{normalized central charge} at $p$ by
\[Z_p(v)=(e_1+ \mathsf i\, e_2,v)\text{ for }v\in \Lambda_{\bR}.\]
Note that changing the orthonormal basis multiplies $Z_p$ by a scalar with norm one, so $|Z_p(v)|$ is well defined.

\begin{defn}
For every point $p\in\bD$, we identify the tangent space $T_p\bD$ with $\Hom_{\bR}(p,p^\perp)$ and equip $p^\perp$ with the positive definite form $-(\bullet,\bullet )$.

The \emph{trace metric} on $\bD$ is defined to be
$$
g_p(U,V)=\operatorname{Tr}(U^{\intercal}V) = -\sum_{j=1}^2(Ue_j,Ve_j) \qquad (U,V\in T_p\bD),
$$
where $U^{\intercal}$ denotes the adjoint of $U$.
We denote the induced distance by $d_{\bD}$.
\end{defn}

\begin{lem}
\label{lem:trace-hadamard}
The trace metric makes $\bD$ a Hadamard manifold.

For every negative definite subspace $W\subseteq \Lambda_{\bR}$,
$$
L_W=\{p\in\bD:p\subseteq W^\perp\}
$$
is a closed, convex, totally geodesic Hadamard submanifold.
\end{lem}

\begin{proof}
Since $\bD$ is a Riemannian symmetric space of noncompact type, it is complete and simply connected. Moreover, its sectional curvature is nonpositive by \cite{Helgason}*{\S V, Theorem~3.1}. Hence $\bD$ is a Hadamard manifold.\\

\noindent For every negative definite subspace $W\subseteq \Lambda_\bR$, we may consider the involution acting by $-1$ on $W$ and by $1$ on $W^\perp$. Since $W^\perp$ contains a positive two-plane, this involution preserves the chosen component $\bD$, and induces an isometry of $\bD$ whose fixed locus is precisely $L_W$.
Indeed, since $W$ is negative definite, every invariant positive two-plane $p$ satisfies \[p = (p\cap W) \oplus (p \cap W^\perp)=p \cap W^\perp.\]

Being the fixed locus of an isometry, the submanifold $L_W$ is closed and totally geodesic, and is convex by the uniqueness of geodesics.

Hence $L_W$ is itself a Hadamard manifold.
\end{proof}

We now describe the geodesics of $\bD$ with respect to the trace metric. For $p\in\bD$ and $U\in T_p\bD\cong\Hom_\bR(p,p^\perp)$, we consider the endomorphism
$$
\widehat{U}\coloneqq
\begin{bmatrix}
 0 & U^{\intercal}\\
 U & 0
\end{bmatrix}
\in\mathfrak{so}(2,\rho)
$$
with respect to the decomposition $\Lambda_\bR \cong p \oplus p^\perp$.
By the standard geodesic formula for Riemannian symmetric spaces \cite{Helgason}*{Chapter~IV, Theorem~3.3(iii)},  the geodesic with initial point $p$ and initial velocity $U$ is given by
$$
\exp_p(sU)=\exp(s\widehat U)\cdot p.
$$

\begin{lem}
\label{lem:2.3}
Choose an oriented orthonormal eigenbasis $e_1,e_2$ of $U^{\intercal}U$ with eigenvalues $\lambda_1^2,\lambda_2^2$, where $\lambda_j\geq0$.
Then for every $s\in\bR$, an oriented orthonormal basis of $\exp_p(sU)$ is given by
$$
e_j(s)\coloneqq
\begin{cases}
\cosh(\lambda_j s)e_j+ \frac{\sinh(\lambda_j s)}{\lambda_j} Ue_j, & \text{ if } \lambda_j>0,\\
e_j, & \text{ if } \lambda_j=0.
\end{cases}
$$
Moreover, for every $v\in p^\perp$, the function 
$s\mapsto |Z_{\exp_p(sU)}(v)|$ is nondecreasing on $[0,\infty)$, and we have
$$
|Z_{\exp_p(U)}(v)|^2\geq (Ue_1,v)^2+(Ue_2,v)^2.
$$
\end{lem}

\begin{proof}
For $\lambda_j>0$, we have
$$
\widehat{U}(e_j)=\lambda_j \left(\frac{Ue_j}{\lambda_j}\right), \qquad
\widehat{U}\left(\frac{Ue_j}{\lambda_j}\right)=\lambda_j e_j.
$$
Therefore
$$
\exp(s\widehat{U})(e_j)=\cosh(\lambda_j s)e_j+\sinh(\lambda_j s) \frac{Ue_j}{\lambda_j}.
$$
For $\lambda_j=0$, we have $\widehat{U}(e_j)=0$, therefore
$\exp(s\widehat{U})(e_j)=e_j$.
The first assertion then follows from $\exp_p(sU)=\exp(s\widehat{U})\cdot p$.

For $v\in p^\perp$, we have $(e_j,v)=0$, hence
$$
|Z_{\exp_p(sU)}(v)|^2 = \sum_{\lambda_j>0} \frac{\sinh^2(\lambda_j s)}{\lambda_j^2}
(U e_j,v)^2.
$$
Each summand is nondecreasing for $s\geq0$, proving the monotonicity.
Setting $s=1$ and using $\sinh(\lambda_j)\geq\lambda_j$ gives the desired inequality.
\end{proof}

\begin{lem}
\label{lem:Zconvex}
For every $v\in \Lambda_\bR$, the function $p\mapsto |Z_p(v)|$ is geodesically convex on $\bD$.
\end{lem}

\begin{proof}
Since $p\mapsto |Z_p(v)|$ is continuous, it suffices to prove the midpoint inequality along every geodesic segment.

Consider the geodesic segment $\{\exp_p(sU):-1\leq s\leq1\}$ in $\bD$.
For each $s$, we compute $Z_{\exp_p(sU)}$ with respect to the orthonormal basis $\{e_1(s),e_2(s)\}$ given by Lemma~\ref{lem:2.3}.
Since
$$
\frac{e_j(-1)+e_j(1)}{2}=\cosh(\lambda_j)e_j,
$$
we have
$$
\left|\tfrac{1}{2}\left(Z_{\exp_p(-U)}(v)+Z_{\exp_p(U)}(v)\right)\right|^2
=\cosh^2(\lambda_1)(e_1,v)^2+\cosh^2(\lambda_2)(e_2,v)^2 \geq |Z_p(v)|^2.
$$
Therefore,
$$
|Z_p(v)| \leq \tfrac{1}{2}\left|\left(Z_{\exp_p(-U)}(v)+Z_{\exp_p(U)}(v)\right)\right|
\leq \tfrac{1}2\left(Z_{\exp_p(-U)}(v)|+|Z_{\exp_p(U)}(v)|\right),
$$
as desired.
\end{proof}

\subsection{Root hyperplanes and incident root systems}

Let \[\Delta=\{\delta\in \Lambda:(\delta,\delta)=-2\}\] be the set of roots. 

For each $\delta\in\Delta$, the \emph{root hyperplane} \[H_\delta=\{p\in\bD:\delta\in p^\perp\}\] is a closed, totally geodesic Hadamard submanifold of real codimension two by Lemma~\ref{lem:trace-hadamard}. Let
$$
\bD^\circ=\bD\backslash\bigcup_{\delta\in\Delta}H_\delta.
$$

\begin{defn}
For $p\in\bD$, we denote by \[R_p=\Delta\cap p^\perp\] the set of \emph{incident roots} at $p$. We call $\dim \operatorname{Span}_{\bR}R_p$ the \emph{incident rank} at $p$. The \emph{exact-incidence stratum} through $p$ is the connected component of $\{q\in\bD:R_q=R_p\}$ containing $p$.
\end{defn}

\begin{lem}
\label{lem:root-local-finiteness}
The root hyperplanes are locally finite. For every $p\in\bD$, the set $R_p$ is a finite root system of ADE type in $(\operatorname{Span}_{\bR}R_p,-(\ ,\ ))$, possibly reducible or empty.
\end{lem}

\begin{proof}
For each $\delta\in\Delta$, the reflection $s_\delta(v)=v+(v,\delta)\delta$ is an integral isometry fixing every point in $H_\delta$. Thus, for any compact subset $K\subseteq\bD$, we have
$$
H_\delta\cap K\neq\emptyset
\quad\Longrightarrow\quad
s_\delta(K)\cap K\neq\emptyset.
$$
Locally finiteness then follows from the proper discontinuity of the action of the integral isometries preserving $\bD$.

For $\delta\in R_p$, the reflection $s_\delta$ permutes $R_p$. Since all roots have squared length two and integral  pairings, the set $R_p$ forms a finite simply laced root system in its span. Hence each irreducible component is of type $A$, $D$ or $E$ by \cite{Hum72}*{Sections~11.3 and 4}.
\end{proof}

\begin{lem}
\label{lem:Zgap}
Fix a norm $\|\cdot\|$ on $\Lambda_\bR$.
For every $p\in\bD$, there exist a neighborhood $U$ of $p$, constants $B,\kappa>0$ such that
$$
|Z_q(v)|\geq B\|v\|,  \qquad 
|Z_q(v)|\geq\kappa
$$
for every $q\in U$ and every nonzero $v\in \Lambda\backslash R_p$ with $v^2\geq-2$.
\end{lem}

\begin{proof}
We follow the argument of \cite{Bri08}*{Lemma~8.1}.
Let $\|\cdot\|_p$ be the norm on $\Lambda_\bR\cong p\oplus p^\perp$ obtained by reversing the sign of the pairing on $p^\perp$.
Then
$$
\|v\|_p^2=2|Z_p(v)|^2-v^2 \qquad (v\in \Lambda_\bR).
$$
It follows that 
$$
|Z_p(v)|\geq\frac{1}{2}\|v\|_p \qquad \text{ if } v^2\geq-2 \text{ and } \|v\|_p\geq2.
$$
Observe that among the finitely many nonzero lattice vectors $v$ with $v^2\geq-2$ and $\|v\|_p<2$, only roots in $R_p$ can satisfy $Z_p(v)=0$.
Thus, there exists $B>0$ such that 
$$
|Z_p(v)|\geq 2B\|v\| \qquad (v\in \Lambda\backslash R_p, \ v^2\geq-2).
$$
Choose a neighborhood $U$ of $p$ such that $\|Z_q-Z_p\|_{\text{op}}<B$ for every $q\in U$.
Then, for every such $v$ and $q\in U$, we have $|Z_q(v)|\geq B\|v\|$.
The second statement then follows from the discreteness of $\Lambda$.
\end{proof}

\subsection{The universal cover and its metric completion}
Let
$$
\pi\colon \widetilde{\bD^\circ}\to\bD^\circ
$$
be the universal cover.
We equip $\widetilde{\bD^\circ}$ with the pullback of the trace metric, and denote its metric completion by $\overline{\widetilde{\bD^\circ}}$.

For $p\in\bD$, choose a ball $U_p$ centered at $p$ meeting only hyperplanes through $p$. Let
$$
\bD_p=\bD\backslash\bigcup_{\delta\in R_p}H_\delta.
$$

\begin{lem}
\label{lem:local-universal-cover}
The composition
$$
U_p\cap\bD^\circ\hookrightarrow\bD^\circ\hookrightarrow\bD_p
$$
is a homotopy equivalence.
In particular, the first inclusion induces an injection of fundamental groups
$$
\pi_1(U_p\cap\bD^\circ) \hookrightarrow \pi_1(\bD^\circ),
$$
and each component of $\pi^{-1}(U_p\cap\bD^\circ)$ is a universal cover of $U_p\cap\bD^\circ$.
\end{lem}

\begin{proof}
Since the root hyperplanes are complete and totally geodesic, 
the exponential map at $p$ identifies each hyperplane through $p$ with its tangent space at $p$.
Thus radial shrinking gives a homotopy equivalence.
The remaining assertions follow from covering space theory.
\end{proof}

\begin{prop}
\label{prop:completion-geodesic-homotopy}
The space $\overline{\widetilde{\bD^\circ}}$ is geodesic and $\widetilde{\bD^\circ}\hookrightarrow\overline{\widetilde{\bD^\circ}}$ is a homotopy equivalence.
\end{prop}

\begin{proof}
This follows from \cite{Allcock}*{Theorem~6.1 and Lemma~6.2}, since the local coverings are universal by Lemma~\ref{lem:local-universal-cover}, and the tangent arrangements are complexified finite Coxeter arrangements, whose complements are aspherical by Deligne's theorem \cite{Deligne72}.
\end{proof}

\subsection{Radial distances and maximal lifted strata}

\begin{prop}
\label{prop:localliftstabilizer}
The map $\pi\colon\overline{\widetilde{\bD^\circ}}\to\bD$ is surjective and $\pi^{-1}(\bD^\circ)=\widetilde{\bD^\circ}$.
Let $p\in\bD$ and choose $R>0$ such that $U=B_{\bD}(p,R)$ meets only root hyperplanes through $p$.
Then the following statements hold.
\begin{enumerate}[label=(\roman*)]
    \item\label{item:lls1} The connected components $V$ of $\pi^{-1}(U\cap\bD^\circ)$ correspond bijectively to the lifts $b$ of $p$ via $b\in\overline V$.
    The stabilizer of $b$ in $\pi_1(\bD^\circ)$ is conjugate to the local fundamental group $\pi_1(U\cap\bD^\circ)$.
    Moreover, $\overline V$ meets every fiber over $U$ and
    $$
    d(b,x)=d_{\bD}(p,\pi(x))\qquad(x\in\overline V).
    $$
    \item\label{item:lls2} Over each exact-incidence stratum, $\pi$ is a covering and a local isometry.
    \item\label{item:lls3} Every geodesic of length less than $R$ starting at a lift of $p$ projects isometrically to a geodesic in $\bD$.
    If its other endpoint lies in $\widetilde{\bD^\circ}$, then so does its interior.
\end{enumerate}
Moreover, $R$ can be chosen uniformly as $p$ varies in a compact subset of an exact-incidence stratum.
\end{prop}

\begin{proof}
Fix $p\in\bD$ and let $U$ be as above. 
Decompose
$$
\pi^{-1}(U\cap\bD^\circ) = \coprod_{i\in I} V_i
$$
into connected components in $\widetilde{\bD^\circ}$.
By Lemma~\ref{lem:local-universal-cover}, each $V_i$ is a universal cover of $U\cap\bD^\circ$.
Since $\pi$ preserves lengths of paths in $\widetilde{\bD^\circ}$, it extends to a $1$-Lipschitz map from $\overline{\widetilde{\bD^\circ}}$ to $\bD$.

Choose $z\in V_i$ and consider $q=\pi(z)$.
We can join $p$ and $q$ by the geodesic $\gamma\colon [0,1]\to U$ with $\gamma(0)=p$.
By total geodesy, $\gamma((0,1])$ avoids all root hyperplanes.
We lift $\gamma$ backwards to a path $\tilde\gamma$ with $\tilde\gamma(1)=z$.
Since
$$
\lim_{t\to 0^{+}} L(\tilde{\gamma}|_{[t,1]})=L(\gamma)<\infty,
$$
the lift converges to a point $z_i\in\overline{V}_i$ over $p$.
To see that $z_i$ is independent of $z$, join two choices of $z$ by a path of length $\ell$ in $V_i$.
Since $\bD$ is Hadamard, the lifted radial contraction about $p$ sends this path to one of length at most $t\ell$ at time $t$.
Letting $t\to0$ shows that $z_i$ is independent of $z$.

For $b=z_i$ and $x\in V_i$, we have
$$
d(b,x)\leq d_\bD(p,\pi(x))=d_\bD(\pi(b),\pi(x))\leq d(b,x).
$$
The first inequality follows by lifting the geodesic from $\pi(x)$ to $p$, and the last one follows since $\pi$ is $1$-Lipschitz.
By continuity, the equality holds for all $x\in\overline V_i$.
In particular, $\pi^{-1}(p)\cap\overline V_i=\{z_i\}$.

If $i\neq j$, we claim that $d(z_i,z_j)\neq0$.
Take $x_i\in V_i$ and $x_j\in V_j$.
Any curve in $\widetilde{\bD^\circ}$ joining $x_i$ and $x_j$ projects to a curve joining $\pi(x_i)$ and $\pi(x_j)$ which must leave $U$.
Consequently,
$$
d(x_i,x_j)\geq R-d_\bD(\pi(x_i),p)+R-d_\bD(\pi(x_j),p).
$$
Letting $x_k\to z_k$ for $k=i,j$, we obtain
$$
d(z_i,z_j)\geq 2R>0.
$$
The same estimate also establishes the correspondence between $\pi^{-1}(p)$ and the set of connected components of $\pi^{-1}(U\cap\mathbb D^{\circ})$.
If $p\in\bD^\circ$, each $V_i$ already contains a lift of $p$.
Consequently,
$$
\pi\colon\overline{\widetilde{\bD^\circ}}\to\bD
\text{ is surjective, and }
\pi^{-1}(\bD^\circ)=\widetilde{\bD^\circ}.
$$

The correspondence is equivariant, so the stabilizer of $z_i$ is the stabilizer of $V_i$, which is conjugate to $\pi_1(U\cap\bD^\circ)$.
Since the deck transformation group acts transitively on the $V_i$, the surjectivity of $\pi$ and the above decomposition of $\pi^{-1}(U)$ imply that each $\overline{V}_i$ meets every fiber over $U$. This proves \ref{item:lls1}.

Since $\pi$ is $1$-Lipschitz, a geodesic of length less than $R$ starting at $b=z_i$ lies in $\pi^{-1}(U)$, and hence in $\overline{V}_i$ by connectedness.
For two points $x,y$ on this geodesic, with $y$ between $b$ and $x$, we have
$$
d(x,y) = d(x,b) - d(y,b)
= d_\bD(\pi(x),p) - d_\bD(\pi(y),p)
\leq d_\bD(\pi(x),\pi(y)).
$$
The reverse inequality holds since $\pi$ is $1$-Lipschitz.
Thus the geodesic projects isometrically.
If the other endpoint lies in $\widetilde{\bD^\circ}$, the projected geodesic avoids all root hyperplanes except possibly at $p$, by total geodesy of the hyperplanes.
Hence the interior of the original geodesic lies in $\widetilde{\bD^\circ}$.
This proves \ref{item:lls3}.

For \ref{item:lls2}, let $S$ be the exact-incidence stratum through $p$.
For any $q\in S\cap U$, every root hyperplane meeting $U$ passes through $q$.
Since $U$ is convex, the radial contraction argument above applies with $q$ in place of $p$, keeping $U$ and $V_i$ fixed.
Thus there is a unique lift $z_i(q)$ of $q$ in $\overline V_i$, and
$$
d(z_i(q),x)=d_\bD(q,\pi(x))\qquad (x\in\overline V_i).
$$
Taking $x=z_i(q')$ for $q'\in S\cap U$, we see that $q\mapsto z_i(q)$ is an isometry onto its image.
Moreover,
$$
\pi^{-1}(S\cap U)=\coprod_{i\in I} z_i(S\cap U),
$$
where each $z_i(S\cap U)=\overline V_i\cap\pi^{-1}(S\cap U)$ is open in $\pi^{-1}(S\cap U)$ by the separation estimate above.
This proves \ref{item:lls2}.

Finally, the union of the root hyperplanes not containing $S$ is closed by local finiteness and disjoint from $S$.
Thus $R$ can be chosen uniformly on compact subsets of $S$.
\end{proof}

Suppose that $\Delta\neq\emptyset$. Fix $p\in\bD$ of maximal incident rank $k$ and put $W=\operatorname{Span}_{\bR}R_p$. We call each connected component of $\pi^{-1}(L_W)$ a \emph{maximal lifted stratum}.

\begin{lem}
\label{lem:maximal-strata}
Let $B$ be a maximal lifted stratum over $L_W$. Then the following hold.
\begin{enumerate}[label=(\roman*)]
    \item\label{item:maximal-strata-1} $R_q=R_p$ for every $q\in L_W$.
    \item\label{item:maximal-strata-2} The restriction $\pi|_B\colon B\to L_W$ is an isometry.
    In particular, $B$ is closed in $\overline{\widetilde{\bD^\circ}}$ and proper.
    \item\label{item:maximal-strata-3} For any simple basis $\delta_1,\ldots,\delta_k$ of $R_p$, there exists $c>0$ such that, near each point of $B$, we have
    $$
    \sum_{i=1}^k |Z_{\pi(x)}(\delta_i)|\geq c\,d(x,B).
    $$
\end{enumerate}
\end{lem}

\begin{proof}
First, note that $R_p\subseteq R_q$ for every $q\in L_W$, since $q\subseteq W^\perp$ is equivalent to $W\subseteq q^\perp$. If there exists $\delta\in R_q\backslash R_p$, then $\delta\notin W$, since $W\subseteq p^\perp$. This implies that $W\oplus\bR\delta\subseteq W_q$, contradicting the maximality of the incident rank at $p$. This proves \ref{item:maximal-strata-1}.

By \ref{item:maximal-strata-1}, $L_W=\{q\in\bD:R_q=R_p\}$. Since $L_W$ is connected, it is an exact-incidence stratum. Thus, by Proposition~\ref{prop:localliftstabilizer}\ref{item:lls2}, the map $\pi\colon\pi^{-1}(L_W)\to L_W$ is a covering and a local isometry. Since $L_W$ is simply connected by Lemma~\ref{lem:trace-hadamard}, this covering is trivial. In particular, $\pi|_B\colon B\to L_W$ is a bijective local isometry.

To show that it is a global isometry, we pick $x,y\in B$ and let $p',q'\in L_W$ be their images. We choose a geodesic $\gamma$ in $L_W$ connecting $p'$ and $q'$. Since $L_W$ is totally geodesic and convex in $\bD$, we have $L(\gamma)=d_\bD(p',q')$. Now its lift $\widetilde{\gamma}$ in $B$ is a curve joining $x$ and $y$ and $L(\widetilde{\gamma})=L(\gamma)$. Consequently,
$$
d(x,y) \leq L(\widetilde{\gamma}) = L(\gamma) = d_\bD(p',q') \leq d(x,y).
$$
So $\pi|_B\colon B\to L_W$ is an isometry.
In particular, $B$ is complete and hence closed.
Since $L_W$ is proper by the Hopf--Rinow theorem, so is $B$.
This proves \ref{item:maximal-strata-2}.

To prove \ref{item:maximal-strata-3}, fix a simple basis $\delta_1,\ldots,\delta_k$ of $R_p$ and a point $b\in B$.
By \ref{item:maximal-strata-1}, $R_{\pi(b)}=R_p$ and hence $W_{\pi(b)}=W$.
Thus, replacing $p$ by $\pi(b)$, we may assume that $\pi(b)=p$.

For $x\in\overline{\widetilde{\bD^\circ}}$, let $q$ be the nearest point of $L_W$ to $\pi(x)$, and  $\pi(x)=\exp_q(A)$. Then we have $A\in (T_qL_W)^\perp\cong\Hom_\bR(q,W)$. Let $b'\in B$ be the unique lift of $q$. As $x\to b$, we have $q\to p$, and hence $b'\to b$ by \ref{item:maximal-strata-2}. For $x$ sufficiently close to $b$, Proposition~\ref{prop:localliftstabilizer}\ref{item:lls3} gives
$$
d(x,B)\leq d(x,b')=d_\bD(\pi(x),q)=\sqrt{\operatorname{Tr}(A^{\intercal}A)}.
$$

Since $\delta_i\in W\subseteq q^\perp$, Lemma~\ref{lem:2.3} gives
$$
    |Z_{\pi(x)}(\delta_i)|^2 \geq (Ae_1,\delta_i)^2+(Ae_2,\delta_i)^2 =(e_1,A^{\intercal}\delta_i)^2+(e_2,A^{\intercal}\delta_i)^2 =\|A^{\intercal}\delta_i\|^2.
$$
Since the $\delta_i$'s form a basis of $W$, the map $T\mapsto\sum_{i=1}^k\|T\delta_i\|$ defines a norm on $\Hom_\bR(W,q)$.
Thus
$$
    \sum_{i=1}^k |Z_{\pi(x)}(\delta_i)|
    \geq \sum_{i=1}^k\|A^{\intercal}\delta_i\|
    \geq c\|A\|\geq c\,d(x,B),
$$
where $c>0$ depends only on the chosen basis of $W$.
This proves \ref{item:maximal-strata-3}.
\end{proof}

\section{Stability conditions and mass functions}
\label{sec:Stab-Mass}

\subsection{Stability conditions and the period domain}
We recall the basic definitions of Bridgeland stability conditions~\cite{Bri07}, and explain how the period domain of the preceding section arises for K3 categories.

\subsubsection{Bridgeland stability conditions}

\begin{defn}\label{def:slicing}
A \emph{slicing} $\sP$ of a triangulated category $\sD$ is a collection of full additive subcategories $\sP(\phi)\subseteq\sD$, indexed by $\phi\in\bR$, satisfying the following conditions:
\begin{enumerate}[label=(\alph*)]
    \item\label{enum:slicing1}
    For every $\phi\in\bR$, we have $\sP(\phi+1)=\sP(\phi)[1]$.
    \item\label{enum:slicing2}
    If $\phi_1>\phi_2$ and $E_i\in\sP(\phi_i)$, then $\Hom(E_1,E_2)=0$.
    \item\label{enum:slicing3}
    Every nonzero object $E\in\sD$ admits a finite sequence of morphisms
    $$
    0 = E_0 \xrightarrow{s_1} E_1 \xrightarrow{s_2} \cdots \xrightarrow{s_m} E_m = E 
    $$
    with $F_i\coloneqq\operatorname{cone}(s_i)\in\sP(\phi_i)$ for some $\phi_1>\cdots>\phi_m$.
\end{enumerate}
\end{defn}

The filtration in Definition~\ref{def:slicing}\ref{enum:slicing3} is unique up to isomorphism. It is called the \emph{Harder--Narasimhan filtration} of $E$, and the objects $F_i$ are its \emph{Harder--Narasimhan factors}.  We denote by
$$
\phi^+_{\sP}(E) \coloneqq \phi_1, \qquad \phi^-_{\sP}(E) \coloneqq \phi_m
$$
for their largest and smallest phases.

\begin{defn}
A (numerical) stability condition on $\sD$ consists of a pair of datum $\sigma=(Z,\sP)$, where
\begin{itemize}
    \item $Z\colon\Kn(\sD)\rightarrow\C$ is a group homomorphism, and
    \item $\sP$ is a slicing of $\sD$,
\end{itemize}
such that:
\begin{enumerate}[label=(\roman*)]
    \item For any $0 \neq E \in \sP(\phi)$, we have $Z(v(E)) \in\R_{>0}\cdot e^{\mathfrak{i}\pi\phi}$.
    \item There exists a quadratic form $Q$ on $\Kn(\sD)_\R$ such that
        \begin{itemize}
            \item $Q$ is negative definite on $\ker Z$, and
            \item $Q(v(E))\geq0$ for every $E\in\sP(\phi)$ and every $\phi\in\bR$.
        \end{itemize}
\end{enumerate}
The second condition is called the \emph{support property}.
\end{defn}

We often abbreviate $Z(v(E))$ to $Z(E)$.
The nonzero objects of $\sP(\phi)$ are called \emph{semistable of phase $\phi$}, and the simple objects in $\sP(\phi)$ are called \emph{stable}. 
We denote the set of all stability conditions on $\sD$ as $\Stab(\sD)$, which carries a generalized metric: for any $\sigma_1=(Z_1,\sP_1)$ and $\sigma_2=(Z_2,\sP_2)$ in $\Stab(\sD)$, define
$$
\operatorname{dist}(\sigma_1,\sigma_2) \coloneqq \sup_{0\neq E\in \sD} 
\left\{ \left|\phi^+_{\sP_1}(E)-\phi^+_{\sP_2}(E)\right|,
\left|\phi^-_{\sP_1}(E)-\phi^-_{\sP_2}(E)\right|,
\|Z_1-Z_2\| \right\} \in [0,+\infty],
$$
where $\|\cdot\|$ denotes any fixed norm on the finite-dimensional vector space $\Hom_{\Z}(\Kn(\sD), \C)$.

\begin{thm}[{\cite{Bri07}}]
The forgetful map to the central charge
$$
\Forg\colon \Stab(\sD)\to \Hom_{\Z}(\Kn(\sD), \bC), \qquad \sigma=(Z,\sP)\mapsto Z
$$
is a local homeomorphism.
\end{thm}

In particular, the space $\Stab(\sD)$ becomes a complex manifold of dimension $\operatorname{rank} \Kn(\sD)$. 
We usually call it the \emph{stability manifold} of $\sD$.
It carries a natural free $\bC$-action:
$$
\sigma=(Z,\sP) \mapsto \sigma\cdot z = (e^{-i\pi z}Z, \sP(\cdot + \operatorname{Re}z)) 
\qquad (z\in\bC).
$$
The real part of $z$ shifts the phases, while the imaginary part of $z$ scales the central charges.

\subsubsection{The period map for K3 categories}\label{sec:periodmap}
From now on, we will focus on K3 categories $\sD$ as that in Assumption~\ref{assumption:K3-cat}.
In particular, the Mukai pairing $(v(E),v(F))=-\chi(E,F)$ defines a bilinear form $\Kn(\sD)_{\R}$ of signature $(2,\rho)$. 
The pairing identifies the space $\Kn(\sD)_\R$ and its dual $\Hom_\Z(\Kn(\sD),\R)$, as well as the space $\Kn(\sD)_\bC$ and $\Hom_\Z(\Kn(\sD),\C)$.

There is a connected component $\Stab^\dagger(\sD)$ of the stability manifold such that the forgetful map to the central charge
$$
\Forg \colon \Stab^\dagger(\sD) \to \Hom_\Z(\Kn(\sD),\C) \cong \Kn(\sD)_\bC
$$
is a covering map to its image.
With respect to the tradition as that in \cite{Bri08}, we shall denote an element in $\Kn(\sD)_\C$ as $\Omega$.
In other words, for a stability condition $\sigma$, we have
$$
Z_\sigma(-)=(\Omega_\sigma,-).
$$
The image of $\Forg$ consists of elements $\Omega$ in (one of the two connected components in) $\Kn(\sD)_\C$ satisfying the following conditions:
\begin{enumerate}[label=(\roman*)]
    \item The space $\mathrm{span}_\R\{\operatorname{Re} \Omega, \operatorname{Im} \Omega\}$ is a positive definite two-plane in $\Kn(\sD)_\R$.
    \item For every root $\delta\in\Kn(\sD)$ with $(\delta,\delta)=-2$, one has $(\Omega,\delta)\neq 0$.
\end{enumerate}

At this stage, it is convenient to take the quotient by the $\bC$-action on $\Stab^\dagger(\sD)$. Since this action multiplies the central charge by a nonzero complex scalar, the forgetful map descends to a map
$$
\Forg \colon \Stab^\dagger(\sD)/\bC \to \mathbb{P}(\Kn(\sD)_\bC),
\qquad [\sigma] \mapsto [\Omega_\sigma].
$$
Following \cite{BB17}, we call a stability condition $\sigma$ \emph{reduced} if $(\Omega_\sigma,\Omega_\sigma)=0$, or equivalently, if $\operatorname{Re} \Omega_\sigma$ and $\operatorname{Im} \Omega_\sigma$ are orthogonal and have the same length. We denote the locus of reduced stability conditions by $\Stab^\dagger_{\mathrm{red}}(\sD)$.

For a reduced stability condition, the projective class $[\Omega]$ is uniquely determined by the oriented two-plane
$$
\operatorname{span}_\bR\{\operatorname{Re}\Omega,\operatorname{Im}\Omega\}
\subseteq \Kn(\sD)_\bR,
$$
since any two positively oriented orthogonal bases of equal-length vectors differ by a rotation and a common rescaling.
Under this identification, the forgetful map induces a map
$$
\Forg \colon \Stab^\dagger_{\mathrm{red}}(\sD)/\bC \to \bD,
\qquad [\sigma]\mapsto \operatorname{span}_\bR\{\operatorname{Re}\Omega_\sigma,\operatorname{Im}\Omega_\sigma\},
$$
where $\bD$ is the period domain introduced in Section~\ref{sec:period-domain} associated with $\Lambda=\Kn(\sD)$.
Then, as explained in Remark~\ref{rmk:assumption-k3}, Assumption~\ref{assumption:K3-cat} implies that the image of $\Forg$ lies in $\bD^\circ$ and that
$$
\Forg \colon \Stab^\dagger_{\mathrm{red}}(\sD)/\bC \to \bD^\circ
$$
is a covering map.
Therefore, we have covering maps
$$
\widetilde{\bD^\circ} \to \Stab^\dagger_{\mathrm{red}}(\sD)/\bC \to \bD^\circ.
$$

\begin{rmk}
The pullback of the trace metric on $\bD^\circ$ to $\Stab^\dagger_{\red}(\sD)/\bC$ agrees (up to a constant) with the Weil--Petersson metric defined in \cite{FKY}*{Definition~3.3 and Proposition~3.4}.
\end{rmk}

\subsection{Normalized mass functions and geodesic convexity}\label{sec:massfunction}
We recall the definition of mass function, which will play the crucial role in this paper. 

\begin{defn}
Let $\sigma=(Z,\sP)\in\Stab(\sD)$, and let $F_1,\ldots,F_n$ be the Harder--Narasimhan factors of a nonzero object $E\in\sD$. The \emph{mass} of $E$ with respect to $\sigma$ is
$$
M_\sigma(E) \coloneqq \sum_{i=1}^n |Z_\sigma(F_i)|.
$$
\end{defn}

For each $E$, the mass function $M_E \colon \sigma \mapsto M_\sigma(E)$ is continuous by \cite{Bri07}*{Proposition~8.1}.  We will also use the triangle inequality for mass \cite{Ikeda21}*{Proposition~3.3}: For every exact triangle $A\to E\to B\to A[1]$, we have
$$
M_\sigma(E)\leq M_\sigma(A)+M_\sigma(B).
$$

\begin{defn}
The \emph{normalized mass function} of an object $E\in\sD$ is defined as
$$
m_E\colon \Stab^\dagger(\sD)/\bC \to \bR_{>0}, \qquad [\sigma] \mapsto \tfrac{M_\sigma(E)}{\sqrt{(\Omega_\sigma,\overline{\Omega}_\sigma)/2}}.
$$
By abuse of notation, we also denote by $m_E$ its restriction to $\Stab^\dagger_{\mathrm{red}}(\sD)/\bC$, and the pullback of this restriction along the covering map $\widetilde{\bD^\circ} \to \Stab^\dagger_{\mathrm{red}}(\sD)/\bC$.
\end{defn}

For reduced stability conditions, we have 
$$
\tfrac12(\Omega_\sigma,\overline{\Omega}_\sigma) = 
(\operatorname{Re}\Omega_\sigma,\operatorname{Re}\Omega_\sigma) = 
(\operatorname{Im}\Omega_\sigma,\operatorname{Im}\Omega_\sigma).
$$

The following proposition, which builds on the convexity established in Lemma~\ref{lem:Zconvex}, is the starting point of our metric approach to the contractibility of $\Stab^\dagger(\sD)$.

\begin{prop}
\label{prop:massconvY}
For every object $E\in\sD$, the normalized mass function $m_E$ is geodesically convex on $\widetilde{\bD^\circ}$.
\end{prop}

\begin{proof}
Again, as that in Lemma \ref{lem:Zconvex}, since $m_E$ is continuous, it suffices to prove the local midpoint inequality along every geodesic, in other words, for every geodesic $\gamma\colon[-1,1]\to \widetilde{\bD^\circ}$, there exists $0<t\leq1$
such that
$$
m_E(\gamma(t))+m_E(\gamma(-t))\geq 2m_E(\gamma(0)).
$$
Choose local representatives $\sigma_t$ varying continuously near $t=0$, and let $F_1,\ldots,F_n$ be the Harder--Narasimhan factors of $E$ with respect to $\sigma_0$. By continuity of the phases functions, for $|t|\ll 1$, we have
$$
\phi_{\sigma_t}^-(F_i)> \phi_{\sigma_t}^+(F_{i+1}) \qquad (1\leq i<n).
$$
Consequently, the Harder--Narasimhan filtration of $E$ with respect to $\sigma_t$ is a refinement of that with respect to $\sigma_0$. Hence
$$
m_E(\gamma(t)) = \sum_{i=1}^n m_{F_i}(\gamma(t))
\geq \sum_{i=1}^n |Z_{\pi(\gamma(t))}(v(F_i))|,
$$
with equality at $t=0$. Since $\pi$ is a local isometry, Lemma~\ref{lem:Zconvex} gives
$$
m_E(\gamma(t))+m_E(\gamma(-t)) \geq 2\sum_{i=1}^n |Z_{\pi(\gamma(0))}(v(F_i))| =2m_E(\gamma(0)),
$$
as desired.
\end{proof}

\subsection{Extension of mass functions to the metric completion}
In this subsection, we study the extension of the normalized mass function $m_E$ to the metric completion $\overline{\widetilde{\bD^\circ}}$.
We begin by establishing an estimate for $m_E$ as we approach a point of $\overline{\widetilde{\bD^\circ}}$ along a short geodesic segment in $\widetilde{\bD^\circ}$.

\begin{lem}
\label{lem:radial-mass-estimate}
Let $K$ be a compact subset of an exact-incidence stratum of $\bD$. Then there exist $\epsilon, C>0$ such that for every object $E\in\sD$ and every unit-speed geodesic $\gamma\colon[0,t]\to\overline{\widetilde{\bD^\circ}}$ with $\gamma(0)\in\pi^{-1}(K)$, $0<t<\epsilon$ and $\gamma((0,t])\subseteq \widetilde{\bD^\circ}$, we have
$$
m_E(\gamma(s))\leq e^{C(t-s)}m_E(\gamma(t)) \qquad (0<s\leq t).
$$
\end{lem}

\begin{proof}
We first claim that there exist $\epsilon,C>0$ depending only on $K$ such that, whenever $t<\epsilon$, the function
$$
s\mapsto e^{Cs}|Z_{\pi(\gamma(s))}(v)|
$$
is nondecreasing on $(0,t]$ for every nonzero $v\in \Kn(\sD)$ with $v^2\geq-2$.

By Proposition~\ref{prop:localliftstabilizer}, for $\epsilon$ sufficiently small, $\pi(\gamma(s))$ is a unit-speed geodesic. For $v\in R_{\pi(\gamma(0))}$,  the function $s\mapsto|Z_{\pi(\gamma(s))}(v)|$ is nondecreasing by Lemma~\ref{lem:2.3}, so the claim holds for any $C\geq0$.

Suppose now that $v\notin R_{\pi(\gamma(0))}$. By Lemma~\ref{lem:Zgap}, there exist a compact neighborhood $U$ of $K$ and a constant $B>0$ such that $|Z_q(v)|\geq B\|v\|$ for every $q\in U$ and every such $v$. Moreover, compactness of $U$ gives a constant $L>0$ such that
$$
\big| |Z_q(v)| - |Z_{q'}(v)| \big| \leq L \|v\| d_{\bD}(q,q') \qquad 
(q,q'\in U).
$$
Shrinking $\epsilon$ if necessary, we may assume that $\pi(\gamma([0,t]))\subseteq U$. Hence, for $0<s<u\leq t$, we have
$$
|Z_{\pi(\gamma(s))}(v)| \leq |Z_{\pi(\gamma(u))}(v)|+L\|v\|(u-s)
\leq \left(1+\frac{L}{B}(u-s)\right)|Z_{\pi(\gamma(u))}(v)|.
$$
Taking $C=\frac{L}{B}$ proves the claim.

Let $u\in(0,t]$. Refine the Harder--Narasimhan filtration of $E$ at $\gamma(u)$ into stable factors $A_1,\ldots,A_r$. Then $v(A_i)^2\geq-2$ for every $i$.
By openness of stability, the $A_i$'s remain stable near $\gamma(u)$.
Thus, for $s<u$ sufficiently close to $u$, we have
$$
e^{Cs}m_E(\gamma(s)) \leq e^{Cs}\sum_i|Z_{\pi(\gamma(s))}(v(A_i))|
\leq e^{Cu}\sum_i|Z_{\pi(\gamma(u))}(v(A_i))|=e^{Cu}m_E(\gamma(u)).
$$
By continuity, this implies that $e^{Cs}m_E(\gamma(s))$ is nondecreasing.
\end{proof}

\begin{defn}
For $E\in\sD$, define its extended mass on $\overline{\widetilde{\bD^\circ}}$ by
$$
\overline{m}_E(b)\coloneqq\liminf_{\substack{x\to b\\x\in \widetilde{\bD^\circ}}}m_E(x)
=\lim_{\epsilon\to0^+}\inf_{x\in B_\epsilon(b)\cap \widetilde{\bD^\circ}} m_E(x)\in[0,\infty].
$$
\end{defn}

\begin{prop}
\label{prop:mass-boundary-estimate}
The function $\overline{m}_E$ is 
$\operatorname{Deck}\left(\widetilde{\bD^\circ}\to\Stab^\dagger_\red(\sD)/\bC\right)$-invariant,
finite, lower semicontinuous, and agree with $m_E$ on $\widetilde{\bD^\circ}$. Moreover,
\begin{enumerate}[label=(\roman*)]
    \item\label{item:MBE1} For every $x\in\overline{\widetilde{\bD^\circ}}$, we have $\overline{m}_E(x)\geq|Z_{\pi(x)}(v(E))|$.
    \item\label{item:MBE2} For every $b\in\overline{\widetilde{\bD^\circ}}$, there are $\epsilon,C>0$, independent of $E$, such that 
\begin{equation}
\label{eqn:boundary-mass-lower}
\overline m_E(x)\geq e^{-C d(b,x)}\overline m_E(b) \qquad (d(b,x)<\epsilon).
\end{equation}
    \item\label{item:MBE3} If $\overline{m}_E$ vanishes at one point of a connected lifted stratum of constant incidence, then it vanishes at every point of that stratum.
\end{enumerate}
\end{prop}

\begin{proof}
Lower semicontinuity follows from the definition, and the continuity of $m_E$ gives $\overline{m}_E=m_E$ on $\widetilde{\bD^\circ}$. The $\operatorname{Deck}\left(\widetilde{\bD^\circ}\to\Stab^\dagger_\red(\sD)/\bC\right)$-invariance follows from that of $m_E$ and the fact that deck transformations extend to isometries of $\overline{\widetilde{\bD^\circ}}$.\\

\noindent Statement \ref{item:MBE1} follows from the corresponding inequality on $\widetilde{\bD^\circ}$ and continuity of $p\mapsto |Z_p(v(E))|$.

\noindent For statement \ref{item:MBE2}, fix $b\in\overline{\widetilde{\bD^\circ}}$ and choose $\epsilon,C>0$ as in Lemma~\ref{lem:radial-mass-estimate}. Let $x\in\overline{\widetilde{\bD^\circ}}$ with $0<d(b,x)<\epsilon$. Since $x$ need not lie in $\widetilde{\bD^\circ}$, we first consider $y\in \widetilde{\bD^\circ}$ sufficiently close to $x$ so that $0<d(b,y)<\epsilon$.

Let $\gamma\colon[0,t]\to\overline{\widetilde{\bD^\circ}}$ be a unit-speed geodesic from $b$ to $y$, where $t=d(b,y)$.
By the definition of $\overline{m}_E$ and Lemma~\ref{lem:radial-mass-estimate}, we have
$$
\overline{m}_E(b)
\leq \liminf_{s\to0}m_E(\gamma(s))
\leq e^{C d(b,y)}m_E(y).
$$
In particular, $\overline{m}_E(b)$ is finite.
Taking the lower limit as $y\in \widetilde{\bD^\circ}$ tends to $x$, we obtain
$$
\overline{m}_E(b)\leq e^{C d(b,x)}\overline{m}_E(x).
$$

\noindent Statement \ref{item:MBE3}: By Lemma~\ref{lem:radial-mass-estimate}, the constants $\epsilon,C>0$ above can be chosen uniformly as $b$ varies in a small neighborhood within its lifted stratum. Thus, for every $x$ sufficiently close to $b$ in the same lifted stratum, applying \eqref{eqn:boundary-mass-lower} in both directions gives
$$
e^{-C d(b,x)}\overline m_E(b) \leq \overline m_E(x)  \leq e^{C d(b,x)}\overline m_E(b).
$$
Hence the zero locus of $\overline{m}_E$ is both open and closed in the lifted stratum. This proves \ref{item:MBE3} by connectedness.
\end{proof}

\subsection{Boundary root systems and spherical objects}
We relate the root systems arising at the boundary to spherical objects in $\sD$.
The following proposition shows that every root in the kernel of the limiting central charge admits a spherical representative whose normalized mass vanishes at the given boundary point.

\begin{prop}
\label{prop:boundaryroottospherical}
For every $b\in\overline{\widetilde{\bD^\circ}}\backslash \widetilde{\bD^\circ}$ and every $\delta\in R_{\pi(b)}$, there is a spherical object $E$ of class $\delta$ such that $\overline{m}_{E}(b)=0$.
\end{prop}

\begin{proof}
Suppose first that $R_{\pi(b)}=\{\pm\delta\}$. We follow the argument of \cite{BB17}*{Lemma~5.3}. By Lemma~\ref{lem:Zgap}, in a sufficiently small neighborhood of $\pi(b)$, the absolute values of the central charges of all possible stable classes other than $\pm\delta$ are uniformly bounded away from zero.  Hence there are no walls for objects of class $\delta$ in this neighborhood.

Moreover, a stable object of class $\delta$ must exist in each connected lift of this neighborhood with the hyperplane removed.  Indeed, otherwise Lemma~\ref{lem:Zgap} gives a uniform support property for all semistable objects. By \cite{BayerShortproof}*{Theorem~1.2}, we could then deform a stability condition in this lift to one with central charge $Z_{\pi(b)}$, contradicting Assumption~\ref{assumption:K3-cat}. Consequently, there exists a spherical object $E$ of class $\delta$ which remains stable in a neighborhood of $b$. Thus $\overline m_E(b)=0$.

For general $R_{\pi(b)}$, choose a sufficiently small neighborhood $U$ of $\pi(b)$ meeting only the incident hyperplanes, and let $V$ be the component of $\pi^{-1}(U\cap\bD^\circ)$ whose closure contains $b$. For a given $\delta\in R_{\pi(b)}$, choose $p'\in H_\delta\cap U$ arbitrarily close to $\pi(b)$ and on no other root hyperplane, so $R_{p'}=\{\pm\delta\}$.  By Proposition~\ref{prop:localliftstabilizer}, there is a lift $b'\in\overline{V}$ of $p'$ with
$$
d(b,b')=d_\bD(\pi(b),p').
$$
Choose it close enough so that~\eqref{eqn:boundary-mass-lower} applies.  The rank-one case supplies a spherical object $E$ of class $\delta$ with $\overline{m}_E(b')=0$.  Then
$$
0=\overline{m}_E(b')\geq e^{-C d(b,b')}\overline{m}_E(b)\geq0.
$$
This proves the assertion.
\end{proof}

\section{From spherical mass convexity to contractibility}
\label{sec:Convexity-Contractible}

Throughout this section, we assume that $\overline{m}_E$ is geodesically convex on $\overline{\widetilde{\bD^\circ}}$ for every spherical object $E\in\sD$.
The goal of this section is to prove that $\widetilde{\bD^\circ}\to\Stab^\dagger_\red(\sD)/\bC$ is an isomorphism, and then that $\overline{\widetilde{\bD^\circ}}$ is contractible.

\subsection{Simply connectedness of the stability component}
Recall that there are covering maps
$$
\widetilde{\bD^\circ} \to \Stab^\dagger_\red(\sD)/\bC \to\bD^\circ.
$$
We start with a boundary stratum $L_W\subseteq\bD\backslash\bD^\circ$ of maximal incident rank $k$, and a maximal lifted stratum $B$ of $\pi^{-1}(L_{W})$. Let $\delta_1,\ldots,\delta_k$ be a simple basis of the incident root system of $L_W$. By Proposition~\ref{prop:boundaryroottospherical} and Proposition~\ref{prop:mass-boundary-estimate}\ref{item:MBE3}, there exist spherical objects $E_1,\ldots,E_k$ with 
$$
v(E_i)=\delta_i, \qquad \overline{m}_{E_i}(b)=0 \quad (b\in B).
$$
Define
$$
F=\sum_{i=1}^k \overline{m}_{E_i} \colon \overline{\widetilde{\bD^\circ}} \to \bR_{\geq0}.
$$

\begin{prop}
\label{prop:sum-of-mass-at-max-incidence}
The function $F$ is $\operatorname{Deck}\left(\widetilde{\bD^\circ} \to \Stab^\dagger_\red(\sD)/\bC\right)$-invariant, lower semicontinuous, and geodesically convex.  Moreover,
\begin{enumerate}[label=(\roman*)]
    \item $F^{-1}(0)=B$,
    \item There exists $c>0$ such that $F(x)\geq c\cdot d(x,B)$ for every $x\in\overline{\widetilde{\bD^\circ}}$.
\end{enumerate}
\end{prop}

\begin{proof}
The first assertions and $B\subseteq F^{-1}(0)$ follows from Proposition~\ref{prop:mass-boundary-estimate} and the convexity assumption.

Near each point of $B$, Lemma~\ref{lem:maximal-strata} gives
\[F(x) \geq \sum_{i=1}^k |Z_{\pi(x)}(\delta_i)| \geq c\cdot d(x,B).\]
It remains to extend this inequality globally.

Let $x\notin B$. Since $B$ is proper by Lemma~\ref{lem:maximal-strata}, there exists a nearest point $z\in B$ to $x$.
Choose a constant-speed geodesic $\gamma\colon[0,1]\to\overline{\widetilde{\bD^\circ}}$ from $z$ to $x$, on which we have $d(\gamma(t),B))=td(x,B)$.
Using the local estimate above, for sufficiently small $t>0$, we have
$$
tF(x)\geq  F(\gamma(t)) \geq c\cdot d(\gamma(t),B) = t c\cdot d(x,B),
$$
where the first inequality follows from the convexity of $F$. Dividing by $t$ gives the desired bound. Since $B$ is closed, it follows that $F^{-1}(0)=B$.
\end{proof}

\begin{cor}
\label{cor:H-fix-max-incidence}
For every $b\in\overline{\widetilde{\bD^\circ}}$ such that $\pi(b)$ has maximal incidence rank, we have
$$
\operatorname{Deck}\left(\widetilde{\bD^\circ} \to \Stab^\dagger_\red(\sD)/\bC\right)  \subseteq \Stab_{\pi_1(\bD^\circ)}(b).
$$
\end{cor}

\begin{proof}
Let $B$ be the maximal lifted stratum containing $b$, and construct $F$ as above.
By Proposition~\ref{prop:sum-of-mass-at-max-incidence}, we have that $\operatorname{Deck}\left(\widetilde{\bD^\circ} \to \Stab^\dagger_\red(\sD)/\bC\right) $ preserves the stratum $B=F^{-1}(0)$. Moreover, as every deck transformation commutes with $\pi$ and $\pi|_B$ is injective, the group fixes $B$ pointwise.
\end{proof}

We next find another point $b'$ such that $\pi(b')$ also has maximal incidence rank, with $\Stab_{\pi_1(\bD^\circ)}(b)\cap\Stab_{\pi_1(\bD^\circ)}(b')=\{1\}$.

\begin{lem}
\label{lem:displacing-isometry}
Let $\Lambda$ be a lattice of signature $(2,\rho)$ with $\rho>0$. For every finite set $R\subseteq \Lambda\backslash\{0\}$, there exists an integral isometry $g\in\SO^+(\Lambda)$ such that $gR\cap R=\emptyset$.
\end{lem}

\begin{proof}
Since $\SO(\Lambda_\bQ)$ is a semisimple algebraic group of noncompact type, the Borel density theorem \cite{Borel69}*{Proposition~15.12(i)} implies that $\SO^+(\Lambda)$ is Zariski dense in $\SO(\Lambda_\bQ)$. 
For each $u,v\in R$, the condition $gu=v$ defines a proper closed subset of $\SO(\Lambda_\bQ)$.
By Zariski density, we may choose $g\in\SO^+(\Lambda)$ outside this union.
\end{proof}

\begin{lem}
\label{lem:disjoint-incidence-stabilizer}
Suppose $R_p\cap R_{p'}=\emptyset$.
For any lifts $b,b'$ of $p,p'$, respectively, we have
$$
\Stab_{\pi_1(\bD^\circ)}(b)\cap\Stab_{\pi_1(\bD^\circ)}(b')=\{1\}.
$$
\end{lem}

\begin{proof}
Recall that the homomorphism
$$
q_p\colon {\pi_1(\bD^\circ)}\to \pi_1(\bD_p)
$$
is injective on the local fundamental group $\pi_1(U_p\cap\bD^\circ)$ by Lemma~\ref{lem:local-universal-cover}.

Since $R_p\cap R_{p'}=\emptyset$, no hyperplane through $p$ contains $p'$.
Hence we may choose $U_{p'}$ sufficiently small, so that $U_{p'}\subseteq \bD_p$.
Then the inclusion $U_{p'}\cap\bD^\circ\hookrightarrow\bD_p$ factors through $U_{p'}$, thus $\pi_1(U_{p'}\cap\bD^\circ)\subseteq\ker q_p$.

By Proposition~\ref{prop:localliftstabilizer}, the stabilizers of $b$ and $b'$ are conjugate to the local fundamental groups $\pi_1(U_p\cap\bD^\circ)$ and $\pi_1(U_{p'}\cap\bD^\circ)$, respectively.
Thus,
$$
\Stab_{\pi_1(\bD^\circ)}(b)\cap \ker q_p=\{1\}, \qquad \Stab_{\pi_1(\bD^\circ)}(b')\subseteq \ker q_p.
$$
This proves the assertion.
\end{proof}

\begin{thm}
\label{thm:Stab-simply-connected}
Let $\sD$ be a triangulated category satisfying Assumption~\ref{assumption:K3-cat}.
Suppose that $\overline{m}_E$ is geodescially convex on $\overline{\widetilde{\bD^\circ}}$ for every spherical object $E\in\sD$.
Then $\Stab^\dagger(\sD)$ is simply connected.
\end{thm}

\begin{proof}
It suffices to show that $\operatorname{Deck}\left(\widetilde{\bD^\circ} \to \Stab^\dagger_\red(\sD)/\bC\right) $  is trivial.
If $\Delta=\emptyset$, then $\bD^\circ=\bD$ is contractible.
Otherwise, choose $p\in\bD\backslash\bD^\circ$ of maximal incidence rank.
By Lemma~\ref{lem:displacing-isometry}, there is an integral isometry $g$ preserving $\bD$ such that $R_{gp}\cap R_p=\emptyset$.
For any lifts $b,b'$ of $p,gp$, respectively, Corollary~\ref{cor:H-fix-max-incidence} and Lemma~\ref{lem:disjoint-incidence-stabilizer} give
$$
\operatorname{Deck}\left(\widetilde{\bD^\circ} \to \Stab^\dagger_\red(\sD)/\bC\right) 
\subseteq
\left(\Stab_{\pi_1(\bD^\circ)}(b)\cap\Stab_{\pi_1(\bD^\circ)}(b')\right)=\{1\}.
$$
\end{proof}

\subsection{Metric gradient flow and contractibility}
Fix a maximal lifted stratum $B\subseteq\overline{\widetilde{\bD^\circ}}$ and consider the sum of the extended normalized masses  $F=\sum_{i=1}^k \overline{m}_{E_i}$ constructed above.
By Proposition~\ref{prop:sum-of-mass-at-max-incidence}, $F$ is lower semicontinuous and geodesiccally convex, with
$$
F^{-1}(0)=B, \qquad F(x)\geq c d(x,B).
$$
The key idea is to use the gradient flow of $F$ to retract $\overline{\widetilde{\bD^\circ}}$ onto the contractible stratum $B$.
The linear bound $F(x)\geq c\,d(x,B)$ ensures every flow line to reach $B$ in finite time.

To motivate the construction, recall that the negative gradient flow of a smooth convex function $G\colon \bR^n\to\bR$ satisfies $\dot{x}_t=-\nabla G(x_t)$.
Intuitively, each point moves in the direction of steepest descent.
For any fixed comparison point $y\in\bR^n$, the gradient flow satisfies
$$
\frac{1}{2} \frac{\dif}{\dif t} \|x_t-y\|^2 = 
\langle \nabla G(x_t), y-x_t \rangle
\leq G(y)-G(x_t),
$$
where the last inequality follows from the convexity of $G$.
Integration gives
$$
\frac{\|x_t-y\|^2-\|x_s-y\|^2}{2} + \int_s^t G(x_u) \dif u
\leq(t-s)G(y).
$$

In our setting, $F$ is not smooth everywhere, and $\overline{\widetilde{\bD^\circ}}$ is stratified along its boundary, so the differential equation of the gradient flow does not directly applied.
However, the integration inequality above involves only distances and function values, and thus admits a natural formulation on metric spaces. 
It is known as the \emph{evolution variational inequality (EVI)}.
We prove the following result in Appendix~\ref{sec:appendix}.

\begin{thm}
\label{thm:metric-gradient-flow}
Let $F\colon\overline{\widetilde{\bD^\circ}}\to\bR_{\geq0}$ be lower semicontinuious and geodesically convex.
There exists a continuous map
$$
\Phi\colon [0,\infty)\times\overline{\widetilde{\bD^\circ}} \to \overline{\widetilde{\bD^\circ}}; \qquad (t,x)\mapsto \Phi_t x
$$
with $\Phi_0=\text{id}$, satisfying
\begin{equation}
\label{eqn:EVI-ineq}
\frac{1}{2} d(x_t,y)^2 + \int_s^t F(x_u) \dif u 
\leq \frac{1}{2} d(x_s,y)^2 + (t-s) F(y)
\end{equation}
for all $x,y\in\overline{\widetilde{\bD^\circ}}$ and $0\leq s<t$.
\end{thm}

\begin{proof}
This follows directly from Lemma~\ref{lem:appendix-Y-CTC-Allcock} and Theorem~\ref{thm:appendix-EVI}.
\end{proof}

\begin{prop}
\label{prop:finite-time-arrival}
Let $F$ and $\Phi$ be as in Theorem~\ref{thm:metric-gradient-flow}.
Suppose that $B=F^{-1}(0)$ is nonempty, and there exists $c>0$ such that $F(x)\geq cd(x,B)$ for all $x\in\overline{\widetilde{\bD^\circ}}$.
Then, for every $x\in\overline{\widetilde{\bD^\circ}}$ and $t\geq0$,
$$
d(\Phi_t x,B) \leq \max\{d(x,B)-ct,0\}.
$$
Therefore, the map
$$
\overline{\widetilde{\bD^\circ}}\times[0,1]\to\overline{\widetilde{\bD^\circ}}; \qquad (x,u)\mapsto \Phi_{\frac{ud(x,B)}{c}} x
$$
is a strong deformation retract of $\overline{\widetilde{\bD^\circ}}$ onto $B$.
\end{prop}

\begin{proof}
Fix $x\in\overline{\widetilde{\bD^\circ}}$ and let $r(t)=d(\Phi_t x,B)$.
Using $F(\Phi_u x)\geq c r(u)$, and taking $y\in B$ in (\ref{eqn:EVI-ineq}) gives
$$
\frac{1}{2} r(t)^2 + c \int_s^t r(u) \dif u  \leq 
\frac{1}{2} d(\Phi_tx,y)^2 + c \int_s^t r(u) \dif u \leq \frac{1}{2} d(\Phi_s x, y)^2.
$$
Taking infimum over $y\in B$ on the right gives
$$
\frac{1}{2} r(t)^2 + c \int_s^t r(u) \dif u  \leq \frac{1}{2} r(s)^2 \qquad (0\leq s<t).
$$
Define $q(t)\coloneqq  \max\{d(x,B)-ct,0\} =\max\{r(0)-ct,0\}$.
We would like to show that $q(t)\geq r(t)$ for all $t\geq0$.
A direct integral calculation on $q$ gives
$$
\frac{1}{2} q(t)^2 + c \int_s^t q(u) \dif u = \frac{1}{2} q(s)^2 \qquad (0\leq s<t).
$$
Assume the contrary that $r(t)>q(t)$ for some $t>0$. By continuity and $r(0)=q(0)$, there is a last time $s<t$ at which $r(s)=q(s)$. Then $r>q$ on $(s,t]$, so
$$
0<\frac{1}{2}(r(t)^2-q(t)^2) \leq -c \int_s^t (r(u)-q(u)) \dif u  < 0.
$$
Contradiction.
\end{proof}

\begin{proof}[Proof of Theorem~\ref{thm:intro-convex-to-contractible}]
By Theorem~\ref{thm:Stab-simply-connected} and Proposition~\ref{prop:completion-geodesic-homotopy}, we have homotopy equivalences
$$
\Stab^\dagger(\sD) \simeq \Stab^\dagger_\red(\sD)/\bC \cong \widetilde{\bD^\circ} \simeq \overline{\widetilde{\bD^\circ}}.
$$
Fix a maximal lifted stratum $B$, and take the sum of extended masses $F=\sum_{i=1}^k\overline{m}_{E_i}$.
Proposition~\ref{prop:sum-of-mass-at-max-incidence} gives the hypotheses of Theorem~\ref{thm:metric-gradient-flow} and Proposition~\ref{prop:finite-time-arrival}.
Thus 
$$
\overline{\widetilde{\bD^\circ}} \simeq B  \simeq \star
$$
is contractible.
\end{proof}

\appendix

\section{From centered triangle comparison to the metric gradient flow}
\label{sec:appendix}
In this appendix, we establish the existence of the EVI flow in Theorem~\ref{thm:metric-gradient-flow}.
This would follow from \cite{GN21}*{Theorems~3.2 and 3.3} if $\overline{\widetilde{\bD^\circ}}$ were locally CAT(0), a property that remains conjectural in general \cite{Allcock}.
We show that the following weaker comparison property suffices.

\begin{defn}
A geodesic metric space $(X,d)$ is said to satisfy \emph{centered triangle comparison} if, for every $p\in X$, there is a geodesically convex closed ball $K_p=\overline{B}(p,r_p)$, such that every geodesic $\gamma\colon[0,1]\to K_p$ satisfies
$$
d(p,\gamma(t))^2 \leq (1-t) d(p,\gamma(0))^2 + t d(p,\gamma(1))^2 - t(1-t) d(\gamma(0),\gamma(1))^2 \qquad (0\leq t\leq 1).
$$
\end{defn}

\begin{rmk}
Centered triangle comparison is weaker than the locally CAT(0) condition.
Indeed, in a locally CAT(0) space, one can choose $K_p$ so that the above inequality holds with any point of $K_p$ in place of $p$, cf.~\cite{GN21}*{(2.3)}.
\end{rmk}

\begin{lem}
\label{lem:appendix-Y-CTC-Allcock}
The space $\overline{\widetilde{\bD^\circ}}$ satisfies centered triangle comparison.
\end{lem}

\begin{proof}
For $b\in \widetilde{\bD^\circ}$, the assertion follows from the local isometry to $\bD^\circ$.
Let $b\in\overline{\widetilde{\bD^\circ}}\backslash \widetilde{\bD^\circ}$. 
By the radial shortening argument and the verification of Condition~(A) of Allcock's Theorem~3.1 in \cite{Allcock}*{proof of Theorem~5.1}, there exists a geodesically convex closed ball centered at $b$ in which every geodesic triangle with vertex $b$ satisfies CAT(0) comparison.
Note that these arguments do not require the assumption that the tangent spaces of $\overline{\widetilde{\bD^\circ}}$ are CAT(0).
Comparison along the opposite side gives the desired inequality.
\end{proof}

Theorem~\ref{thm:metric-gradient-flow} is then an immediate consequence of the following result.

\begin{thm}
\label{thm:appendix-EVI}
Let $(X,d)$ be a complete geodesic space satisfying centered triangle comparison, and let $F\colon X\to \bR_{\geq0}$ be lower semicontinuous and geodesically convex.
There exists a continuous map
$$
\Phi\colon [0,\infty)\times X \to X; \qquad (t,x)\mapsto \Phi_t x
$$
with $\Phi_0=\text{id}_X$, such that, writing $x_t=\Phi_t x$, we have
\begin{equation}
\label{eqn:EVI-ineq-appendix}
\frac{1}{2} d(x_t,y)^2 + \int_s^t F(x_u) \dif u 
\leq \frac{1}{2} d(x_s,y)^2 + (t-s) F(y)
\end{equation}
for all $x,y\in X$ and $0\leq s<t$.
\end{thm}

\begin{proof}
Write $D(x,y)=\frac{1}{2}d(x,y)^2$.
Fix an initial point $x\in X$, and keep the weight $w(y)=1+d(x,y)$ fixed in the construction.
For $0<\epsilon\leq1$ and $h>0$, we write $p\rightsquigarrow_h q$ if
$$
D(q,y)-D(p,y) \leq h(F(y)-F(q)) + \epsilon w(y) (F(p)-F(q)) \qquad (y\in X).
$$
One can easily observe that:
\begin{itemize}
    \item If $p\rightsquigarrow_h q$, then $F(p)\geq F(q)$.
    \item If $p\rightsquigarrow_h q$ and $q \rightsquigarrow_k r$, then $p\rightsquigarrow_{h+k} r$.
\end{itemize}

\medskip
\noindent\textbf{Step 1 (construct short steps).}
For every point $p\in X$, consider the closed convex ball $K_p=\overline{B}(p,r_p)$ with the centered triangle comparison. 
We claim that for every $0<h\leq \frac{\epsilon r_p}{w(p)}$, there exists $q\in K_p$ such that $p\rightsquigarrow_h q$.

By the centered triangle comparison, the function $J(\cdot)=D(p,\cdot)+hF(\cdot)$ is lower semicontinuous and $1$-convex on the complete space $K_p$, and hence admits a unique minimizer $q\in K_p$.
For $z\in K_p$, take a geodesic $\gamma$ from $q$ to $z$. 
$$
J(q)\leq J(\gamma(a))
\leq (1-a) J(q) +a J(z) -a(1-a)D(q,z)
$$
Subtracting $(1-a)J(q)$, dividing by $a$, and letting $a\to0$ gives
$$
J(q)+D(q,z)\leq J(z) \qquad (z\in K_p).
$$
Expanding the definition of $J$, we obtain
$$
D(q,z)-D(p,z)\leq h(F(z)-F(q)) - D(p,q) \leq h(F(z)-F(q)) \qquad (z\in K_p).
$$

For arbitrary $y\in X$, take a geodesic from $p$ to $y$, and let $z$ be the point on the geodesic at fraction $\alpha=\frac{h}{h+\epsilon w(y)}$ from $p$ to $y$.
Since $d(p,y)\leq w(p)w(y)$, the condition $h\leq \frac{\epsilon r_p}{w(p)}$ gives
$$
d(p,z)=\alpha d(p,y)\leq \frac{h}{\epsilon w(y)}d(p,y)\leq \frac{h}{\epsilon}w(p)\leq r_p.
$$
Hence $z\in K_p$.
By the triangle inequality, we have $d(q,y)\leq d(q,z)+(1-\alpha)d(p,y)$, which implies
$$
\alpha(D(q,y) - D(p,y)) \leq D(q,z) - D(p,z) \leq h(F(z)-F(q)).
$$
By the convexity of $F$ and that $\frac{h}{\alpha}=h+\epsilon w(y)$, we obtain
$$
D(q,y)-D(p,y) \leq h(F(y)-F(q)) + \epsilon w(y) (F(p)-F(q)).
$$
This proves the claim.

\medskip
\noindent\textbf{Step 2 (reach any prescribed time).}
We claim that for every $p\in X$ and every $h>0$, there exists $q\in X$ such that $p\rightsquigarrow_h q$.

On $[0,h]\times X$, write $(s,x)\preceq(t,y)$ if the two pairs coincide or if $s<t$ and $x\rightsquigarrow_{t-s}y$.
This defines a partial order on $[0,h]\times X$.
We first show that every (strictly) increasing sequence $(t_i,p_i)$ admits an upper bound.
Write $T=\lim_{i\to\infty}t_i\leq h$.
For $j>i$, we have
$$
D(p_i,p_j) \leq (t_j-t_i+\epsilon w(p_i))(F(p_i)-F(p_j)).
$$
Taking $i=1$ shows that $d(p_1,p_j)$, and hence $w(p_j)$, is uniformly bounded.
Since $F(p_i)$ is nonincreasing and bounded below, it converges.
Thus the right-hand side tends to zero as $i,j\to\infty$, showing that $(p_i)$ is Cauchy.
By completeness, $p_i\to p_\infty$ for some $p_\infty\in X$.
For each fixed $i$, passing to the limit as $j\to\infty$ in the defining inequalities for $p_i\rightsquigarrow_{t_j-t_i}p_j$ and using the lower semicontinuity of $F$, we obtain
$$
p_i\rightsquigarrow_{T-t_i}p_\infty.
$$
Hence $(T,p_\infty)$ is an upper bound.

Starting with $(t_1,p_1)=(0,p)$, we inductively construct a nondecreasing sequence $(t_i,p_i)$ as follows.
Put
$$
s_i=\sup\{s\in[0,h]:(t_i,p_i)\preceq(s,q) \text{ for some }q\in X\}.
$$
By the definition of the supremum, we can choose $(t_{i+1},p_{i+1})\succeq(t_i,p_i)$ such that
$$
0\leq s_i-t_{i+1}<\frac{1}{i}.
$$

By the preceding argument, this sequence admits an upper bound $(T,p_\infty)$.
We claim that $(T,p_\infty)$ is maximal.
Indeed, if $(T,p_\infty)\preceq(s,q)$, then $(t_i,p_i)\preceq(s,q)$ for every $i$, and hence
$$
0\leq s-T\leq s_i-t_{i+1}<\frac{1}{i}.
$$
Letting $i\to\infty$, we obtain $s=T$, proving maximality.
By Step~1, we necessarily have $T=h$.
Thus $p\rightsquigarrow_h p_\infty$, as required.

\medskip
\noindent\textbf{Step 3 (construct the limiting flow).}
Fix $T>0$. 
We claim that, as $\epsilon\to 0$, all ``approximate trajectories" from $x$ converge at time $T$ to the same point, independently of the partition and the choices of steps.

Let $0=t_0<t_1<\cdots<t_N=T$ be a partition of mesh at most $\epsilon$, and put $h_i=t_i-t_{i-1}$. 
By Step~2, we can construct an approximate trajectory
$$
x=u_{t_0} \rightsquigarrow_{h_1}u_{t_1}
\rightsquigarrow_{h_2} \cdots
\rightsquigarrow_{h_N}u_{t_N}.
$$
Let $A_\epsilon(T)$ be the set of all possible endpoints $u_T$.
These sets are nonempty and satisfy $A_{\epsilon'}(T) \subseteq A_\epsilon(T)$ for $0 < \epsilon' \leq \epsilon$.
To prove the claim, it suffices to show that
$$
\lim_{\epsilon\to0} \operatorname{diam} A_\epsilon(T) = 0.
$$

We first bound the weights uniformly over all such trajectories.
Composing the steps up to a partition time $a$ gives
$$
D(u_a,x)\leq (a+\epsilon)(F(x)-F(u_a))\leq (T+1)F(x).
$$
Thus $w(u_a)\leq C\coloneqq 1+\sqrt{2(T+1)F(x)}$ at every partition time $a$.

\smallskip
\noindent\emph{Comparison on the same partition.}
Let $u,v$ be two approximate trajectories from $x$ of the same partition.
On each interval $[a,b]$ of the partition, put $h=b-a$.
Applying $u_a\rightsquigarrow_h u_b$ with $y=v_a$ and $v_a\rightsquigarrow_h v_b$ with $y=u_b$, we obtain
$$
\begin{aligned}
D(u_b,v_a) - D(u_a,v_a) & \leq h(F(v_a) - F(u_b)) + C \epsilon (F(u_a) - F(u_b)),\\
D(u_b,v_b) - D(u_b,v_a) & \leq h(F(u_b) - F(v_b)) + C \epsilon (F(v_a) - F(v_b)).
\end{aligned}
$$
Thus, we have
$$
D(u_b,v_b) - D(u_a,v_a) \leq 
C \epsilon (F(u_a) - F(u_b)) + (1+C) \epsilon (F(v_a) - F(v_b)).
$$
Summing over the partition gives
$$
\begin{aligned}
D(u_T,v_T) & \leq C \epsilon (F(x) - F(u_T)) + (1+C) \epsilon (F(x) - F(v_T)) \\
 & \leq (1+2C) \epsilon F(x).
\end{aligned}
$$

\smallskip
\noindent\emph{Comparison on arbitrary partitions.}
Now, let $u,v$ be approximate trajectories on partitions $P,Q$, respectively.
By Step~2, we can choose a third trajectory $z$ from $x$ on the common refinement $P\cup Q$. 
Restricting $z$ to the partition $P$ gives a trajectory on the same partition as $u$, so the previous estimate applies to $u_T,z_T$. 
Similarly, we get the same estimate for $v_T, z_T$. 
Thus
$$
d(u_T,v_T) \leq d(u_T,z_T) + d(z_T,v_T) 
\leq 2 \sqrt{2 (1 + 2C) \epsilon F(x)}.
$$
This proves the desired diameter bound.

\smallskip
\noindent\emph{Passage to the limit.}
Choose $p_n\in A_{1/n}(T)$. 
Since $X$ is complete and $(p_n)$ is a Cauchy sequence, it converges to a point $\Phi_T x\in X$. 
For every $\epsilon>0$ and $u_T \in A_\epsilon(T)$, we have $p_n\in A_\epsilon(T)$ for all sufficiently large $n$, so
$$
d(u_T, \Phi_T x) = \lim_{n\to\infty} d(u_T,p_n)
\leq \operatorname{diam} A_\epsilon(T).
$$
This shows that the limit $\Phi_T x$ is independent of all choices.

\medskip
\noindent\textbf{Step 4 (verify the EVI and continuity).}
Set $\Phi_0 x = x$, and denote $x_t = \Phi_t x$.
First, we prove the endpoint inequality
\begin{equation}
\label{eqn:EVI-endpoint}
D(x_t,y) - D(x_s,y)\leq (t-s)(F(y) - F(x_t))
\end{equation}
holds for every $0\leq s<t$ and $y\in X$.
For partitions of $[0,t]$ containing $s$ with mesh at most $\epsilon$, the nodes $u_s,u_t$ converge to $x_s,x_t$ by Step~3.
Composing the steps on $[s,t]$ gives
$$
D(u_t,y) - D(u_s,y) \leq 
(t-s)(F(y) - F(u_t)) + \epsilon w(y)(F(u_s) - F(u_t)).
$$
The last term is bounded by $\epsilon w(y)F(x)$. 
We then obtain (\ref{eqn:EVI-endpoint}) by letting $\epsilon\to0$.

Taking $y=x_s$ in (\ref{eqn:EVI-endpoint}) gives
$$
0 \leq D(x_t,x_s) \leq (t-s) (F(x_s) - F(x_t)).
$$
Therefore, $t \mapsto F(x_t)$ is nonincreasing, and
$$
d(x_t,x_s)^2 \leq 2(t-s)F(x).
$$
Therefore, the map $t\mapsto x_t$ is continuous.
Summing (\ref{eqn:EVI-endpoint}) over a partition $s=t_0<\cdots<t_N=t$, we obtain
$$
D(x_t,y) - D(x_s,y)+ \sum_{i=1}^N (t_i - t_{i-1}) F(x_{t_i}) \leq (t-s) F(y).
$$
Since $u\mapsto F(x_u)$ is bounded and nonincreasing on $[s,t]$, its Riemann sums converge to its integral.
Letting the mesh tend to zero proves (\ref{eqn:EVI-ineq-appendix}).

Finally, we prove joint continuity by showing that every $\Phi_t$ is nonexpanding.
Let $u_t=\Phi_t x$ and $v_t=\Phi_t z$.
Applying (\ref{eqn:EVI-endpoint}) on $[a,b]$ to $u$ and $v$
with comparison points $v_a$ and $u_b$, respectively, we obtain
$$
D(u_b,v_b)-D(u_a,v_a) \leq (b-a)(F(v_a)-F(v_b)).
$$
Subdividing $[0,t]$ into $n$ equal subintervals gives
$$
D(u_t,v_t)-D(x,z) \leq \frac{t}{n} (F(z)-F(v_t)).
$$
Letting $n\to\infty$, we conclude that
$d(\Phi_t x,\Phi_t z)\leq d(x,z)$.
\end{proof}

\begin{rmk}
The nonexpansion argument in Step~4 of the above proof can also be used to establish both the uniqueness of the EVI flow and the semigroup property 
$\Phi_{s+t}=\Phi_t\circ\Phi_s$.
\end{rmk}

\bigskip
\bibliography{StabK3}
\bibliographystyle{alpha}

\ContactInfo
\end{document}